\documentclass[12pt,letter,reqno]{amsart}
\usepackage[english]{babel}
\usepackage[utf8]{inputenc}
\usepackage{amsmath,amsfonts,amssymb,amsthm}
\usepackage[margin=1in]{geometry}
\usepackage{hyperref}
\usepackage{graphicx}
\usepackage{xfrac}
\usepackage{color}
\usepackage{tikz,tikz-cd}
\usepackage{float}
\usepackage{caption, subcaption}
\usepackage{comment}

\usepackage{scalerel,stackengine}
\stackMath
\newcommand\reallywidehat[1]{%
\savestack{\tmpbox}{\stretchto{%
  \scaleto{%
    \scalerel*[\widthof{\ensuremath{#1}}]{\kern-.6pt\bigwedge\kern-.6pt}%
    {\rule[-\textheight/2]{1ex}{\textheight}}
  }{\textheight}%
}{0.5ex}}%
\stackon[1pt]{#1}{\tmpbox}%
}

\newtheorem{thm}{Theorem}[section]
\newtheorem{lem}[thm]{Lemma}
\newtheorem{cor}[thm]{Corollary}

\newtheorem{prop}[thm]{Proposition}
\newtheorem{conj}[thm]{Conjecture}
\theoremstyle{definition}

\theoremstyle{remark}

\newcommand{\conv}{\mathrm{conv}}

\newcommand{\commentout}[1]{}

\DeclareMathOperator{\aff}{aff}

\renewcommand{\phi}{\varphi}
\renewcommand{\rho}{\varrho}
\renewcommand{\epsilon}{\varepsilon}

\DeclareMathOperator{\ehr}{ehr}
\DeclareMathOperator{\Ehr}{Ehr}
\DeclareMathOperator{\Pyr}{Pyr}

\begin{document}

\title{Weighted Ehrhart $h^*$ nonnegativity for squared linear forms} 

\author[R. Adams]{Robert Adams}
\address{Georgia Institute of Technology, Atlanta, GA, USA}
\email{radams71@gatech.edu}

\date{\today}

\begin{abstract} 
We show that for a squared linear form the weighted $h^*$-polynomial has nonnegative coefficients for every convex lattice $3$-polytope. We present a counterexample in dimension $4$ consisting of a $4$-dimensional simplex and a squared linear form for which there is a negative $h^*$ coefficient.  Together these results settle a conjecture from Berg, Jochemko, and Silverstein on Ehrhart tensor polynomials in every dimension.
\end{abstract}

\maketitle
\section{Introduction}
For a convex polytope $P \subseteq \mathbb{R}^d$ with integer vertices, the Ehrhart polynomial counts the number of lattice points in its integer dilates, $nP$ for $n\in \mathbb{N}$.  A more general problem is to compute the weighted sum for a polynomial $w: \mathbb{R}^d \to \mathbb{R}$ over these lattice points referred to as the \textit{weighted Ehrhart function}
\[
\ehr(nP, w) = \sum_{x \in nP \cap \mathbb{Z}^d}w(x)
\]
The corresponding generating function for $\ehr(nP, w)$ is 
\[
\Ehr(P, w; t) = \sum_{n\geq 0}\ehr(nP, w)t^n
\]
called the \textit{weighted Ehrhart series}.  Our main focus is on the structure of this generating function when $w$ is a homogeneous polynomial of degree $m$, in which case $\Ehr(P, w; t)$ can be written in the form
\[
\Ehr(P, w; t) = \frac{h^*_{P, w}(t)}{(1-t)^{d+m+1}}
\]
where $h^*_{P, w}(t)$ is a polynomial of degree at most $d+m$ called the \textit{weighted $h^*$-polynomial} of $P$.
A fundamental result by Richard Stanley~\cite{Stanley1980}, known as Stanley's nonnegativity theorem, tells us that the $h^*$-polynomial has nonnegative coefficients in the non-weighted case, i.e., when $w(x) = 1$. It remains an open question to fully characterize when nonnegativity holds in the general weighted case. Work by Bajo et al.~\cite{BajoEtAl2024} has established several results in the weighted case, one of which is the following theorem for lattice polygons

\begin{thm}[{\cite[Theorem~3.3]{BajoEtAl2024}}]\label{thm:polygon}
    For every (closed) convex lattice polygon $P$ and every linear form $\ell$, the $h^*$-polynomial of $P$ with respect to $w(x)=\ell(x)^2$ has only nonnegative coefficients.
\end{thm}
In this particular case where $w$ is the product of linear forms, there is a close connection with Ehrhart tensor polynomials, which were introduced by Ludwig and Silverstein~\cite{LudwigSilverstein2017}.  For $r\in \mathbb{N}$, let $\mathbb{T}^r$ be the vector space of rank $r$ symmetric tensors over $\mathbb{R}^d$. The \textit{discrete moment tensor} of rank $r$ of $P$ is defined as
\[
L^r(P) = \sum_{x \in P\cap \mathbb{Z}^d} x^{\otimes r}
\]
where $x^{\otimes r} = x\otimes\dots\otimes x$ and $x^{\otimes 0} = 1$. Ludwig and Silverstein~\cite[Theorem~1]{LudwigSilverstein2017} showed that $L^r(nP)$ is a polynomial in $n$ of degree $r+d$ with coefficients in $\mathbb{T}^r$.  Moreover, there exist tensors $h^r_0(P), h^r_1(P),\dots, h^r_{d+r}(P) \in \mathbb{T}^r$ such that
\[
\sum_{n\geq0} L^r(nP)t^n = \frac{h^r_0(P) + h^r_1(P)t + \dots + h^r_{d+r}(P)t^{d+r}}{(1-t)^{d+r+1}} 
\]
where the numerator is called the $h^r$-\textit{tensor polynomial}.  When $r=2$, these tensor coefficients can be represented as symmetric $d\times d$ matrices, and the natural question of when these matrices are positive semidefinite arises. Berg, Jochemko, and Silverstein~\cite{BergJochemkoSilverstein2018} showed that the $h^2$ coefficients are positive semidefinite in dimensions $d = 1$ and $2$ and posed the following conjecture
\begin{conj}[{\cite[Conjecture~6.1]{BergJochemkoSilverstein2018}}]\label{conj:tensor}
    For $d \geq 1$, the coefficients of the $h^2$-tensor polynomial of a convex lattice polytope in $\mathbb{R}^d$ are positive semidefinite.
\end{conj}
Bajo et al. showed that this conjecture is equivalent to the $d$-dimensional version of Theorem~\ref{thm:polygon}, and along with a 20-dimensional counterexample~\cite[Example~3.7]{BajoEtAl2024}, they showed this conjecture fails for $d\geq 20$.
In this paper, we resolve the remaining cases $3\leq d \leq 19$, proving the following theorem for dimension 3 in Section~\ref{sec:3poly}

\theoremstyle{theorem}
\newtheorem*{thm:3polytope}{Theorem \ref{thm:3polytope}}
\begin{thm:3polytope}
    For every (closed) convex lattice 3-polytope $P$ and every linear form $\ell$, the $h^*$-polynomial of $P$ with respect to $w(x) = \ell(x)^2$ has only nonnegative coefficients.
\end{thm:3polytope}
In Section~\ref{sec:4poly}, we provide a 4-dimensional simplex and a squared linear form for which the weighted $h^*$-polynomial has a negative coefficient.  Moreover, by repeatedly taking pyramids over this simplex with the origin, we show the conjecture fails for all $d\geq4$.


\section{Preliminaries}\label{sec:prelim}
In this section, we introduce some notation and recall several results used throughout this paper.  Our approach is to partition polytopes into half-open simplices, for which Bajo et al.~\cite{BajoEtAl2024} provide an explicit formula for the weighted $h^*$-polynomial.  A result of Köppe and Verdoolaege~\cite{KoppeVerdoolaege2008} can be used to obtain such a partition, and the weighted $h^*$-polynomials are additive over the pieces.

For affinely independent vectors $u_1, \dots, u_{r+1} \in \mathbb{R}^d$ and $0\leq k\leq r+1$, we define the half-open $r$-dimensional simplex with the first $k$ facets removed as
\[
\Delta_r^{(k)} = \left\{\sum_{i=1}^{r+1}c_iu_i \mid c_1, \dots, c_k > 0, c_{k+1}, \dots, c_{r+1} \geq 0, \sum_{i=1}^{r+1}c_i =1\right\}
\]
where the $i$th facet is the one opposite the vertex $u_i$.
The \textit{fundamental parallelepiped} of $\Delta_r^{(k)}$ is the half-open parallelepiped in $\mathbb{R}^{d+1}$ defined as
\[
\Pi\left(\Delta_r^{(k)}\right)  = \left\{\lambda_1v_1 + \dots + \lambda_{r+1}v_{r+1} \mid 0<\lambda_1, \dots, \lambda_k \leq 1, 0 \leq \lambda_{k+1}, \dots, \lambda_{r+1} < 1\right\}
\]
where $v_i = (u_i, 1)$ for all $i$.

From the work of Bajo et al.~\cite{BajoEtAl2024}, the $h^*$-polynomial of $\Delta_r^{(k)}$ with $w$ equal to the product of linear forms $\ell_1, \dots, \ell_m$ can be written in terms of the lattice points in the fundamental parallelepiped.
\begin{prop}[{\cite[Equation~8]{BajoEtAl2024}}]
For an $r$-dimensional half-open simplex,
    \begin{equation}
        h^*_{\Delta_r^{(k)}, w} = \sum_{x\in\Pi\left(\Delta_r^{(k)}\right)\cap\mathbb{Z}^{d+1}}t^{x_{d+1}}\sum_{I_1\uplus\dots\uplus I_{r+1} = [m]}\prod_{i\in I_1}\ell_i(u_1)\dots\prod_{i\in I_{r+1}}\ell_i(u_{r+1})\prod_{j=1}^{r+1}A^{\lambda_j(x)}_{\left|I_j\right|}(t)
    \end{equation}
where $x = \lambda_1(x)v_1 + \dots + \lambda_{r+1}(x)v_{r+1}$ and $A^{\lambda}_{s}(t)$ is the generalized Eulerian polynomial defined by $\sum_{n\geq0}\left(n+\lambda\right)^{s}t^n = \frac{A^{\lambda}_{s}(t)}{(1-t)^{s+1}}$. The second sum runs over all ordered partitions of $[m]$ into $r+1$ sets where $\uplus$ denotes the disjoint union.
\end{prop}

In the case where $w=\ell^2$, we have the following simplified expression
\begin{cor}[{\cite[Lemma~3.1]{BajoEtAl2024}}]
    For an $r$-dimensional half-open simplex and $w=\ell^2$, the weighted $h^*$-polynomial $h^*_{\Delta_r^{(k)}, w}$ is the sum of the contributions
    \begin{equation}\label{eq:2}
        \resizebox{.9 \textwidth}{!}{$\left(\left(\sum(1-\lambda_i)\ell(u_i)\right)^2t^2+\left(\sum \ell^2(u_i)+\left(\sum\ell(u_i)\right)^2
			-\left(\sum\lambda_i\ell(u_i)\right)^2-\left(\sum(1-\lambda_i)\ell(u_i)\right)^2\right)t+\left(\sum\lambda_i\ell(u_i)\right)^2\right)t^{x_{d+1}}$}
    \end{equation}
    of each lattice point $x = \lambda_1v_1 + \dots + \lambda_{r+1}v_{r+1} \in \Pi\left(\Delta_r^{(k)}\right)\cap\mathbb{Z}^{d+1}$.
\end{cor}

Let $P \subset \mathbb{R}^d$ be a $d$-dimensional polytope with facets $F_1, F_2, \dots, F_n$.  A point $q \in \mathbb{R}^d$ is \textit{generic} with respect to $P$ if it is not contained in any of the hyperplanes defined by its facets.  We say a facet $F_i$ is \textit{visible} from $q$ or $q$ is \textit{beyond} $F_i$ if $q$ and $P$ are on opposite sides of the hyperplane $\aff (F_i)$.  Let $I_q = \{i \in \left[n\right]\mid F_i \text{ is visible from }q\}$. Since $P$ is full-dimensional, $I_q \neq [n]$.  Let $H_qP$ be the half-open polytope obtained by removing the facets $F_i$ for $i \in I_q$, i.e.,
\[
H_qP = P \setminus \bigcup_{i\in I_q}F_i
\]

The following result, attributed to Köppe and Verdoolaege~\cite{KoppeVerdoolaege2008}, is a useful tool for obtaining a partition of a polytope into half-open simplices.
\begin{thm}[{\cite[Theorem~3]{KoppeVerdoolaege2008}}, {\cite[Lemma~3.1]{JochemkoSanyal2018}}]
\label{thm:halfopen}
Let $P$ be a polytope and $S_1,\ldots, S_N$ be the maximal cells of a triangulation of $P$. If $q$ is a point which is generic with respect to each $S_i$, then
\[
H_qP \ = \ H_q S_1\uplus H_q S_2 \uplus \cdots \uplus H_q S_N
\]
is a partition into half-open simplices.
\end{thm}

Given a partition of a $d$-dimensional polytope $P = P_1 \uplus \dots \uplus P_N$, it follows from the definition that
\[
\ehr (nP, w) = \ehr (nP_1, w) + \dots + \ehr(nP_N, w)
\]
for integers $n \geq 0$.  Hence, the same holds for the weighted Ehrhart series
\[
\Ehr(P, w; t) = \Ehr (P_1, w;t) + \dots + \Ehr(P_N, w;t)
\]
Moreover, if $P_1, \dots, P_N$ are all $d$-dimensional, the denominators of the above terms are all the same, thus
\[
h^*_{P, w} = h^*_{P_1, w} + \dots + h^*_{P_N, w}
\]

Finally, for polynomials $f, g\in \mathbb{R}[t]$, we introduce the notation $f\succeq g$ to mean coefficient-wise comparison. In particular, we use $f \succeq 0$ to mean that the coefficients of $f$ are nonnegative.

\section{3-Polytopes}\label{sec:3poly}
In this section, we prove Theorem~\ref{thm:3polytope}. First, for a squared linear weight function $w$, we show $h^*_w$ has nonnegative coefficients for all empty tetrahedra, and provide sufficient conditions for nonnegativity in the half-open case in Lemma~\ref{lem:halfopen}.  Removing a vertex of a convex lattice polytope and taking the convex hull of the remaining lattice points gives another convex lattice polytope with one fewer lattice point.  We show that for a suitable vertex, the difference of these two polytopes can be partitioned into half-open empty tetrahedra satisfying the conditions of Lemma~\ref{lem:halfopen}.  By induction, additivity of $h^*$-polynomials over full-dimensional partitions, and direct calculation of an edge case, we are able to extend nonnegativity to all convex lattice 3-polytopes.

\subsection{Empty tetrahedra}

An \textit{affine unimodular transformation} is a mapping $T:\mathbb{R}^d \to \mathbb{R}^d$ of the form
\[
    T(x) = Ax + b
\]
where $A$ is a unimodular matrix and $b \in \mathbb{Z}^d$.

An \textit{empty tetrahedron} is an integral tetrahedron which contains no other integer points besides its four vertices. The following result from G. K. White~\cite{White1964} characterizes all empty tetrahedra up to an affine unimodular transformation.

\begin{thm}[{\cite{White1964}}, {\cite[Theorem~2.4]{BlancoSantos2016}}]
    Any empty tetrahedron is an affine unimodular transformation of a tetrahedron $\Delta_{p,q}$ of the form $u_1 = (0, 0, 0), u_2 = (1, 0, 0), u_3 = (0, 1, 0)$ and $u_4 = (1, p, q)$ where $\gcd (p,q) = 1$
\end{thm}

We would like to determine the integer points in $\Pi\left(\Delta_{p,q}\right)$.  With $v_i = (u_i, 1)$, the volume of $\Pi\left(\Delta_{p,q}\right)$ is the determinant of the matrix whose columns are $v_i$ which is $q$. Hence, $\Pi\left(\Delta_{p,q}\right)$ contains $q$ integer points of the form $\lambda_1v_1 + \lambda_2v_2 + \lambda_3v_3  + \lambda_4v_4$ for $\lambda_1, \lambda_2, \lambda_3, \lambda_4 \in [0, 1)$, that is, $\lambda$'s which make the following take integer values
\begin{align*}
    &\lambda_2 + \lambda_4 
    \\&\lambda_3 + \lambda_4p  
    \\&\lambda_4q  
    \\&\lambda_1 + \lambda_2 + \lambda_3 + \lambda_4
\end{align*}
Immediately from the third line, we get $\lambda_4 = \frac{j}{q}$ for $j = 0, 1, \dots ,q-1$, and then $\lambda_2 = \frac{q-j}{q}$ for $j \geq 1$ and $\lambda_2 = 0$ for $j=0$. For $\lambda_3$, we get $\left\lceil\frac{jp}{q}\right\rceil - \frac{jp}{q} = \frac{q-r_j}{q}$ where $r_j = jp  \mod q$, and from the last expression we get $\lambda_1 = \frac{r_j}{q}$.

An affine unimodular transformation $T$ preserves volumes, so $\Pi\left(T\left(\Delta_{p, q}\right)\right)$ also contains $q$ integer points. For every integer point $\lambda_1v_1 +\dots + \lambda_4v_4 \in \Pi\left(\Delta_{p,q}\right)$, we get a corresponding integer point $\lambda_1T(v_1) + \dots  + \lambda_4T(v_4) \in \Pi\left(T\left(\Delta_{p, q}\right)\right)$ where $T(v_i) = \left(T(u_i), 1\right)$ since $T$ maps $\mathbb{Z}^d$ to $\mathbb{Z}^d$.  Hence, the same values of $\lambda_1, \dots, \lambda_4$ give the integer points in $\Pi\left(T\left(\Delta_{p, q}\right)\right)$.

\begin{prop}\label{prop:tetra}
    For all empty tetrahedra $\Delta$ and $w=\ell^2$ for every linear form $\ell$, $h^*_{\Delta, w} \succeq 0$.
\end{prop}
\begin{proof}
    Using Equation~\eqref{eq:2}, the $h^*_w$-polynomial of an empty tetrahedron with vertices $u_1, \dots, u_4$ is
\begin{align*}
    &\sum_{j=1}^{q-1}\left(\frac{r_j}{q}\ell(u_1) + \frac{q-j}{q}\ell(u_2) + \frac{q-r_j}{q}\ell(u_3) + \frac{j}{q}\ell(u_4)\right)^2t^4
    \\& + \left(q-1\right)\left(\sum_i\ell(u_i)^2 + \left(\sum_i\ell(u_i)\right)^2\right)t^3
    \\& - 2\sum_{j=1}^{q-1}\left(\frac{r_j}{q}\ell(u_1) + \frac{q-j}{q}\ell(u_2) + \frac{q-r_j}{q}\ell(u_3) + \frac{j}{q}\ell(u_4)\right)^2t^3
    \\& + \sum_{j=1}^{q-1}\left(\frac{r_j}{q}\ell(u_1) + \frac{q-j}{q}\ell(u_2) + \frac{q-r_j}{q}\ell(u_3) + \frac{j}{q}\ell(u_4)\right)^2t^2
    \\& + \left(\sum_i\ell(u_i)\right)^2t^2 + \sum_i\ell(u_i)^2t
\end{align*}
The coefficients of $t^4$, $t^2$, and $t$ are nonnegative sums of squares, and hence are always nonnegative.
Looking at the coefficient of $t^3$, multiplying out and using summation formulas, we get the following 
\begin{align*}
    &\left(q-1\right)\left(\sum_i\ell(u_i)^2 + \left(\sum_i\ell(u_i)\right)^2\right)
    - \frac{(q-1)(2q-1)}{3q}\sum_i\ell(u_i)^2
    \\&-\frac{2(q-1)(q+1)}{3q}\left(\ell(u_1)\ell(u_3) + \ell(u_2)\ell(u_4)\right)
    -4\sum_{j=1}^{q-1}\frac{r_jj}{q^2}(\ell(u_1)\ell(u_4) + \ell(u_2)\ell(u_3))
    \\& - 4\sum_{j=1}^{q-1}\frac{qj - r_jj}{q^2}(\ell(u_1)\ell(u_2)  + \ell(u_3)\ell(u_4))
\end{align*}
Letting $S = \sum_{j=1}^{q-1}\frac{r_jj}{q^2}$ and repeatedly completing the square gives the following sum of squares
\begin{align*}
    &\frac{q-1}{3q}\left((2q-1)\left(\sum_{i}\ell(u_i)\right)^2 + \left(\frac{6qS}{q-1} - q - 1\right)((\ell(u_1) - \ell(u_4))^2 + (\ell(u_2) - \ell(u_3))^2)\right.
    \\& \left.+ \left(2q - 1 - \frac{6qS}{q-1}\right)((\ell(u_1) - \ell(u_2))^2 + (\ell(u_3) - \ell(u_4))^2) + (q+4)\sum_{i}\ell(u_i)^2\right)  
\end{align*}

Since $p$ and $q$ are coprime, $r_j$ takes on the values $1, 2,\dots, q-1$ and thus we have the inequality 
\begin{align*}
    \sum_{j=1}^{q-1}\frac{j(q-j)}{q^2} \leq S \leq \sum_{j=1}^{q-1}\frac{j^2}{q^2}
    &\implies
    \frac{(q-1)(q+1)}{6q} \leq S \leq \frac{(q-1)(2q-1)}{6q}
    \\&\implies q+1 \leq \frac{6qS}{q-1} \leq 2q-1
\end{align*}
Thus, the coefficients in the sum of squares are nonnegative for $q \geq 2$ and hence the coefficient of $t^3$ is nonnegative (and for $q=1$ the coefficient is 0).
\end{proof}

In order to combine empty tetrahedra into more general 3-polytopes, we need sufficient conditions for when half-open tetrahedra have nonnegative $h^*$ coefficients.  Every nonzero integer point of $\Pi\left(\Delta_{p,q}\right)$ has all $\lambda_i \in (0,1)$.  So removing the first $k$ facets leaves these points unchanged and replaces the origin with $\sum_{i\leq k} v_i$.  Moreover, the proof of Proposition~\ref{prop:tetra} shows that the contribution from the nonzero points has nonnegative coefficients.  Hence, we only need to examine the contribution of the point $\sum_{i\leq k} v_i$. 
\begin{lem}
\label{lem:halfopen}
    Let $\Delta^{(k)} \subset \mathbb{R}^3$ be a half-open empty tetrahedron with vertices $u_1, u_2, u_3, u_4 \in \mathbb{Z}^3$ with the first $k$ facets removed. Let $\ell \colon \mathbb{R}^3 \to \mathbb{R}$ be a linear form, let $w(x) = \ell(x)^2$, and consider the intervals $I = \conv \left\{\ell(u_i)\mid 1 \leq i \leq k\right\}$ and $J = \conv \left\{\ell(u_i)\mid k < i \leq 4\right\}$. If either of the following conditions is satisfied then $h^*_{\Delta^{(k)}, w} \succeq 0$.
    \begin{itemize}
        \item[(i)] $\Delta^{(k)}$ is either completely closed or completely open ($k=0$ or $4$).
        \item[(ii)] $1 \leq k \leq 3$ and $I \cap J \neq \varnothing$.
    \end{itemize}
\end{lem}
\begin{proof}
    We can write the boundary point as $x = \sum_{i=1}^k v_i$.  We only need to look at what happens to the contribution of $x$ to $h^*_{\Delta^{(k)},w}$; it is sufficient to show 
    Equation~\eqref{eq:2} has nonnegative coefficients for $\lambda_1 = \dots = \lambda_k = 1$ and $\lambda_{k+1} = \dots =\lambda_4 = 0$.

    The $k=0$ case is precisely Proposition \ref{prop:tetra}, and for $k=4$ we have all $\lambda_1 = \dots = \lambda_4 = 1$ and $x$ contributes
    \[
    \left(\sum\ell(u_i)^2\right)t^5 + \left(\sum\ell(u_i)\right)^2t^4
    \]
    whose coefficients are nonnegative.

    For $k=1$, the contribution of $x$ becomes
    \begin{align*}
        &\left(\ell(u_2) + \ell(u_3) + \ell(u_4)\right)^2t^3
        \\&+\left(\ell(u_1)^2 + \ell(u_2)^2 + \ell(u_3)^2 + \ell(u_4)^2 + 2\ell(u_1)\ell(u_2) + 2\ell(u_1)\ell(u_3) + 2\ell(u_1)\ell(u_4)\right)t^2
        \\&+\ell(u_1)^2t
    \end{align*}
    The $t^3$ and $t$ coefficients are squares and thus nonnegative.  The coefficient of $t^2$ is symmetric in $\ell(u_2), \ell(u_3),\ell(u_4)$, and thus we can assume $\ell(u_2) \leq \ell(u_3) \leq \ell(u_4)$. By the assumption $I \cap J \neq \varnothing$, we get $\ell(u_2) \leq \ell(u_1) \leq \ell(u_4)$, which yields the pair of inequalities $\ell(u_1) - \ell(u_2) \geq 0$ and $\ell(u_4) - \ell(u_1)  \geq 0$.
    \[
    0 \leq \left(\ell(u_1) - \ell(u_2)\right)\left(\ell(u_4) - \ell(u_1)\right)
    =\ell(u_1)(\ell(u_2) + \ell(u_4)) -\ell(u_1)^2 - \ell(u_2)\ell(u_4)
    \]
    Now we obtain
    \begin{align*}
        &\ell(u_1)^2 + \ell(u_2)^2 + \ell(u_3)^2 + \ell(u_4)^2 + 2\ell(u_1)\ell(u_2) + 2\ell(u_1)\ell(u_3) + 2\ell(u_1)\ell(u_4)
        \\&\geq \ell(u_1)^2 + \ell(u_2)^2 + \ell(u_3)^2 + \ell(u_4)^2 + 2\ell(u_1)\ell(u_3)
        + 2\ell(u_1)^2 + 2\ell(u_2)\ell(u_4)
        \\&= \left(\ell(u_1) + \ell(u_3)\right)^2 + \left(\ell(u_2) + \ell(u_4)\right)^2
        + 2\ell(u_1)^2
    \end{align*}
    for the coefficient of $t^2$ which is a sum of squares and thus nonnegative.

    For $k=2$, the contribution of $x$ becomes
    \begin{align*}
        &\left(\ell(u_3) + \ell(u_4)\right)^2t^4
        \\&+\left(\left(\ell(u_1) + \ell(u_2) + \ell(u_3) + \ell(u_4)\right)^2 - 2\ell(u_1)\ell(u_2) - 2\ell(u_3)\ell(u_4)\right)t^3
        \\&+\left(\ell(u_1) + \ell(u_2)\right)^2t^2
    \end{align*}
    Here the coefficients of $t^2$ and $t^4$ are squares and thus nonnegative.  The coefficient of $t^3$ is now symmetric in the pairs $\ell(u_1), \ell(u_2)$ and $\ell(u_3), \ell(u_4)$, and hence we can assume $\ell(u_1) \leq \ell(u_2)$ and $\ell(u_3) \leq \ell(u_4)$. By assumption of condition (ii), we have $\left[\ell(u_1), \ell(u_2)\right] \cap \left[\ell(u_3), \ell(u_4)\right] \neq \varnothing$, hence there exists some $y$ such that $\ell(u_1) \leq y \leq \ell(u_2)$ and $\ell(u_3) \leq y \leq \ell(u_4)$.
    \begin{align*}
        \ell(u_1)\ell(u_2) \leq y(\ell(u_1) + \ell(u_2)) - y^2\\
        \ell(u_3)\ell(u_4) \leq y(\ell(u_3) + \ell(u_4)) - y^2
    \end{align*}
    We get
    \begin{align*}
        &\left(\ell(u_1) + \ell(u_2) + \ell(u_3) + \ell(u_4)\right)^2 - 2\ell(u_1)\ell(u_2) - 2\ell(u_3)\ell(u_4)
        \\&\geq \left(\ell(u_1) + \ell(u_2) + \ell(u_3) + \ell(u_4)\right)^2 - 2y(\ell(u_1) + \ell(u_2) + \ell(u_3) + \ell(u_4)) + 4y^2
        \\&= \left(\ell(u_1) + \ell(u_2) + \ell(u_3) + \ell(u_4) - y\right)^2 + 3y^2
    \end{align*}
    for the coefficient of $t^3$ which is a sum of squares and thus nonnegative.

    For $k=3$, the contribution of $x$ becomes
    \begin{align*}
        &\ell(u_4)^2t^5
        \\&+\left(\ell(u_1)^2 + \ell(u_2)^2 + \ell(u_3)^2 + \ell(u_4)^2 + 2\ell(u_4)\ell(u_1) + 2\ell(u_4)\ell(u_2) + 2\ell(u_4)\ell(u_3)\right)t^4
        \\&+\left(\ell(u_1) + \ell(u_2) + \ell(u_3)\right)^2t^3
    \end{align*}
    The coefficients of $t^5$ and $t^3$ are squares and nonnegative, and the coefficient of $t^4$ is nonnegative by swapping $u_4$ and $u_1$ and using the argument from the $k=1$ case.
\end{proof}

\subsection{Extending to general 3-polytopes}

For a lattice 3-polytope, we can remove a vertex and take the convex hull over the remaining lattice points to get a new polytope $P^v = \conv \left(\left(P \cap \mathbb{Z}^3\right) \setminus \{v\}\right)$ which contains one fewer lattice point than $P$.

\begin{lem}\label{lem:Pv}
    Let $P$ be a (closed) convex lattice 3-polytope such that $\left|P \cap \mathbb{Z}^3\right|\geq 5$. There are at most two vertices of $P$ for which $P^v$ is not full-dimensional, and moreover if two such vertices exist the rest of the points in $P\cap \mathbb{Z}^3$ are collinear.
\end{lem}
\begin{proof}
    Suppose $v$ and $v'$ are two such vertices, and write $P \cap \mathbb{Z}^3 = \{u_1, \dots, u_n, v, v'\}$ with $n \geq 3$.  Then $u_1, \dots, u_n, v'$ must be coplanar and let $E_v$ denote that plane, and similarly $u_1, \dots, u_n, v$ must lie in a plane $E_{v'}$.  Since $P$ is full-dimensional, its integer points are not all coplanar, so $E_v \neq E_{v'}$ and $u_1, \dots, u_n$ lie on the line $E_v \cap E_{v'}$.

    Suppose a third such vertex exists; it must be some $u_m$.  Then the points $\{u_i\}_{i\neq m} \cup \{v, v'\}$ lie in a plane $E_m$. Since $n-1 \geq 2$, the plane $E_m$ contains at least two distinct points of the line $E_v \cap E_{v'}$, so $E_v \cap E_{v'} \subset E_m$ and $u_m \in E_m$. This is a contradiction since $P$ is full-dimensional.
\end{proof}

For our next result, we need to restrict to linear forms which take distinct values on $P \cap \mathbb{Z}^d$. Let 
\[
\mathcal{L}(P) = \{\ell \in \left(\mathbb{R}^d\right)^*\mid \forall u,v \in P\cap\mathbb{Z}^d, u \neq v \implies \ell(u) \neq \ell(v)\}
\] 
be the set of such linear forms. We show that this restricted case is sufficient for general linear forms.  
\begin{prop}\label{prop:dense}
    Let $P$ be a $d$-dimensional lattice polytope and let $w(x) = \ell(x)^2$ for some linear form $\ell$.  If $h^*_{P,w} \succeq 0$ for all $\ell \in \mathcal{L}(P)$, then $h^*_{P,w} \succeq 0$  for all $\ell \in \left(\mathbb{R}^d\right)^*$.
\end{prop}
\begin{proof}
    For two distinct integer points $u, v \in \mathbb{Z}^d$, the set $\{\ell \in \left(\mathbb{R}^d\right)^* \mid \ell(u) = \ell(v)\}$ is a hyperplane in $\left(\mathbb{R}^d\right)^*$.  Since $P$ is bounded and moreover $\left|P \cap \mathbb{Z}^d\right|$ is finite,
    \[
    \mathcal{L}(P) = \left(\mathbb{R}^d\right)^* \setminus \bigcup_{\substack{u,v \in P \cap\mathbb{Z}^d\\u\neq v}} \{\ell \in \left(\mathbb{R}^d\right)^* \mid \ell(u) = \ell(v)\}
    \]
    is dense in $\left(\mathbb{R}^d\right)^*$.

    The coefficients of $h^*_{P,w}$ are continuous functions of $\ell$, and thus if all coefficients of $h^*_{P,w}$ are nonnegative on $\mathcal{L}(P)$, they are also nonnegative on all of $\left(\mathbb{R}^d\right)^*$.
\end{proof}

\begin{lem}\label{lem:PQ}
    Let $P$ be a (closed) convex lattice 3-polytope such that $\left|P \cap \mathbb{Z}^3\right|\geq 5$ and let $w(x) = \ell(x)^2$ for some linear form $\ell \in \mathcal{L}(P)$.  If $v$ is a vertex of $P$ such that $P^v$ is full-dimensional and $\min_{x\in P \cap \mathbb{Z}^3} \ell(x) < \ell(v) < \max_{x\in P \cap \mathbb{Z}^3} \ell(x)$, then $h^*_{P\setminus P^v, w} \succeq 0$.
\end{lem}
\begin{proof} 
    Take a triangulation of $P^v$ into empty tetrahedra $S_1, \dots, S_N$ and let $F_1, \dots, F_M$ be the facets of this triangulation on the boundary of $P^v$ which are visible from $v$. Let $\Delta_i = \conv(F_i, v)$. Then $\overline{P \setminus P^v} = \bigcup_{i=1}^M \Delta_i$ is a triangulation into empty tetrahedra, since the only integer point in $P \setminus P^v$ is $v$. 

     Consider the plane $H = \{x \in \mathbb{R}^3: \ell(x) = \ell(v)\}$.  Since $P^v$ is full-dimensional and by assumption has vertices on either side of $H$, $H\cap \operatorname{int}(P^v)$ is nonempty.  Let $q$ be a point in this intersection which is generic with respect to each $\Delta_i$ and $S_i$. Such a point $q$ exists because $\ell$ takes distinct values on all vertices of $\Delta_i$ and $S_i$, so $H$ does not contain any facet of any $\Delta_i$ and $S_i$.

     Apply Theorem \ref{thm:halfopen} to the triangulation of $P = \left(\bigcup_{i=1}^N S_i\right) \cup \left(\bigcup_{i=1}^M \Delta_i\right)$
     \[
     P  = H_q(P) = H_qS_1 \uplus \dots \uplus H_qS_N \uplus H_q\Delta_1 \uplus \cdots \uplus H_q \Delta_M
     \]
     Since $q$ is an interior point of $P^v$, $H_qS_1 \uplus \dots \uplus H_qS_N = P^v$.  Hence,
     \[
     P\setminus P^v =H_q\Delta_1 \uplus \cdots \uplus H_q \Delta_M
     \]
    is a partition of $P\setminus P^v$ into empty half-open tetrahedra.  Thus, we have 
    \[
    h^*_{P\setminus P^v, w} = h^*_{H_q\Delta_1, w} + h^*_{H_q\Delta_2, w} + \dots + h^*_{H_q\Delta_M, w}
    \]
    and hence it suffices to show each $H_q\Delta_i$ satisfies the conditions of Lemma \ref{lem:halfopen}.

    Let $u_1, u_2, u_3$ and $v$ be the vertices of $\Delta_i$ and $G_1, G_2, G_3$ and $G_v = F_i$ be the corresponding opposite facets.  $u_1 - v$, $u_2 - v$, and $u_3 - v$ span $\mathbb{R}^3$, so we can write 
    \[
    q = c_1u_1 + c_2 u_2 + c_3u_3 + c_v v \quad \text{where }c_1 + c_2 + c_3 + c_v = 1
    \]
    by taking $c_v =  1 - c_1 -c_2 - c_3$.  Note $G_j$ is visible from $q$ when $u_j$  and $q$ lie on opposite sides of the plane $\aff(G_j)$, which is precisely when $c_j$ is negative. $G_v$ is visible from $q$ since $q$ is an interior point of $P^v$ and thus $\Delta_i$ and $q$ lie on opposite sides of the plane $\aff(G_v)$. Thus, $c_v$ is negative and all of the $c_j$ are nonzero since $q$ is generic. Applying $\ell$, we get
    \[
    (c_1 + c_2 + c_3) \ell(v) = c_1\ell(u_1) + c_2 \ell(u_2) + c_3 \ell(u_3)
    \]
    Moving the terms with $c_j < 0$ to the left-hand side gives 
    \[
    (c_1 + c_2 + c_3) \ell(v) - \sum_{c_j < 0} c_j\ell(u_j) = \sum_{c_j > 0} c_j\ell(u_j)
    \]
    Here $c_1 + c_2 + c_3 = 1 - c_v > 0$, so all coefficients on both sides are positive, and on each side they sum to $\sum_{c_j > 0}c_j$. Dividing by this sum, we get a convex combination on both sides. Let
    \begin{align*}
    I &= \conv \{\ell(v), \ell(u_j) \mid G_j \text{ is visible from }q\},\\
    J &= \conv \{\ell(u_j) \mid G_j \text{ is not visible from }q\}.
    \end{align*}
    Then $I\cap J \neq \varnothing$, and by Lemma~\ref{lem:halfopen}, $h^*_{H_q\Delta_i, w} \succeq 0$.
\end{proof}
\begin{thm}\label{thm:3polytope}
    For every (closed) convex lattice 3-polytope $P$ and every linear form $\ell$, the $h^*$-polynomial of $P$ with respect to $w(x) = \ell(x)^2$ has only nonnegative coefficients.
\end{thm}
\begin{proof}
    We proceed by induction on $\left|P \cap \mathbb{Z}^3\right|$ which has a minimal value  of 4 in dimension 3.  If $\left|P \cap \mathbb{Z}^3\right| = 4$, then $P$ is a closed empty tetrahedron, and $h^*_{P, w} \succeq 0$ follows from Proposition~\ref{prop:tetra}.

    Now assume $\left|P \cap \mathbb{Z}^3\right| \geq 5$ and the result has been proved for all polytopes with smaller discrete volume.  By Proposition \ref{prop:dense}, it is sufficient to show $h^*_{P, w} \succeq 0$ for all $\ell \in \mathcal{L}(P)$. By Lemma~\ref{lem:Pv}, there are at most two vertices for which $P^v$ is not full-dimensional. If there are fewer than two such vertices, $P$ has at least three vertices for which $P^v$ is full-dimensional.  Since $\ell$ takes distinct values on these vertices, there must be a vertex $v$ which satisfies the conditions of Lemma \ref{lem:PQ}, and the polytope $P^v$ is full-dimensional, has discrete volume $\left|P \cap \mathbb{Z}^3\right| - 1$ and $h^*_{\left(P\setminus P^v\right), w} \succeq 0$.  Applying the induction hypothesis to $P^v$, we get $h^*_{P, w} = h^*_{P^v, w} + h^*_{\left(P\setminus P^v\right), w} \succeq0$.  Otherwise, if there are exactly two vertices for which $P^v$ is not full-dimensional, then by Lemma~\ref{lem:Pv} the rest of the integer points in $P$ are collinear.  We will show $h^*_{P,w} \succeq 0$ in this special case through direct calculation using Equation~\eqref{eq:2}.

    Let $u_1, u_2, \dots, u_n, v, v' \in \mathbb{Z}^3$, $n \geq 3$, be the integer points of $P$ such that $u_1, \dots, u_n$ are ordered by index along a line. We can partition $P$ into $n-1$ half-open empty tetrahedra $S_1, \dots, S_{n-1}$  where $S_i$ has vertices $u_i, u_{i+1}, v, v'$ and the facet $\conv \{u_i, v, v'\}$ is removed from $S_i$ for $i > 1$.  Following the proof of Lemma~\ref{lem:halfopen}, we only need to look at the contribution of the point replacing the origin in each $\Pi(S_i)$. Using Equation~\eqref{eq:2}, the contributions to the coefficients of $t$ and $t^3$ are squares for each $S_i$ and thus the coefficients of $t$ and $t^3$ in $h^*_{P, w}$ are nonnegative.  The contribution to the coefficient of $t^2$ in $h^*_{P, w}$ is
    \begin{align*}
        &\left(\ell(u_1) + \ell(u_2) + \ell(v) + \ell(v')\right)^2 
        \\&+ \sum_{i=1}^{n-2}\left(\ell(u_{i+1})^2 + \ell(u_{i+2})^2 + \ell(v)^2 + \ell(v')^2 + 2\ell(u_{i+2})\ell(u_{i+1}) + 2\ell(u_{i+2})\ell(v) + 2\ell(u_{i+2})\ell(v')\right)
    \end{align*}
    Since integer points on a line are evenly spaced, we can write $u_i = (i-1)u_2 - (i-2)u_1$. Rearranging terms and using summation formulas, we obtain
    \begin{align*}
        &\left(\ell(u_1) + \ell(u_2) + \ell(v) + \ell(v')\right)^2 + (n-2)\ell(v)^2 + (n-2)\ell(v')^2
        \\&\quad+ \sum_{i=1}^{n-2}\Bigl[\left((2i+1)\ell(u_2) - (2i-1)\ell(u_1)\right)^2 + 2(\ell(v) +\ell(v'))\left((i+1)\ell(u_2) - i\ell(u_1)\right)\Bigr]
        \\&= \left(\ell(u_1) + \ell(u_2) + \ell(v) + \ell(v')\right)^2 + (n-2)\ell(v)^2 + (n-2)\ell(v')^2
        \\&\quad+ \left((n^2 - n - 2)\ell(u_2) - (n^2 - 3n + 2)\ell(u_1)\right)\left(\ell(v) + \ell(v')\right)
        \\&\quad+ \sum_{i=1}^{n-2}\Bigl[\left(4i^2 + 4i + 1\right)\ell(u_2)^2 - 2\left(4i^2 - 1\right)\ell(u_1)\ell(u_2) + \left(4i^2 - 4i + 1\right)\ell(u_1)^2\Bigr]
        \\&= \left(\ell(u_1) + \ell(u_2) + \ell(v) + \ell(v')\right)^2 + (n-2)\ell(v)^2 + (n-2)\ell(v')^2
        \\&\quad+ \left((n^2 - n - 2)\ell(u_2) - (n^2 - 3n + 2)\ell(u_1)\right)\left(\ell(v) + \ell(v')\right)
        \\&\quad+ \left(\frac{4(n-1)(n-2)(2n-3)}{6} + 2(n-1)(n-2) + n - 2\right)\ell(u_2)^2
        \\&\quad- 2\left(\frac{4(n-1)(n-2)(2n-3)}{6} - n + 2\right)\ell(u_1)\ell(u_2)
        \\&\quad+ \left(\frac{4(n-1)(n-2)(2n-3)}{6} - 2(n-1)(n-2) + n - 2\right)\ell(u_1)^2
    \end{align*}
    Through repeatedly completing the square, we get the following sum of squares
    \begin{align*}
        &\frac{n}{2}((n-1)\ell(u_2) - (n-3)\ell(u_1) + \ell(v) + \ell(v'))^2
        +\frac{n-2}{2}(\ell(v) - \ell(v'))^2
        \\&\quad+ \frac{(n-1)(n-2)}{6(5n-3)} \left((5n-3)\ell(u_2) - (5n-9)\ell(u_1)\right)^2 + \frac{24n(n-2)}{6(5n-3)}\ell(u_1)^2
    \end{align*}
    As $n\geq 3$, the coefficient of each square in the above expression is nonnegative; thus, the coefficient of $t^2$ in $h^*_{P, w}$ is nonnegative.
\end{proof}
Bajo et al.~\cite{BajoEtAl2024} derived an equivalence between weighted $h^*$-polynomials having nonnegative coefficients for squared linear forms and $h^2$-tensor polynomials having positive semidefinite coefficients. For details and proof, see~\cite[Section~4]{BajoEtAl2024}.
\begin{cor}
    The $h^2$-tensor polynomial of any lattice 3-polytope has only positive semidefinite coefficients.
\end{cor}
\section{A Counterexample in Dimension 4}\label{sec:4poly}
The following counterexample was found by computing $h^2$-tensor polynomial coefficients of simplices with normalized volume $V$ of the form $\conv\{e_1,e_2, e_3, e_4, v\}$ where $v = (v_1, v_2, v_3, v_4)$ for $0\leq v_1, v_2, v_3 < V$ and $|v_1 + v_2 + v_3 + v_4 - 1|= V$ using PyNormaliz~\cite{Normaliz}.  Up to affine unimodular transformation, every lattice 4-simplex with a unimodular facet can be written in this form~\cite[Remark~1.7]{IVS21}. We took the linear form $\ell$ to be a scaled and rounded eigenvector corresponding to a negative eigenvalue of an $h^2$ coefficient. We now verify directly, using Equation~\eqref{eq:2}, that the corresponding weighted $h^*$-polynomial has a negative coefficient.

Consider the $4$-dimensional simplex $\Delta = \conv\{u_1, \dots, u_5\} \subseteq \mathbb{R}^4$ where $u_1, \dots, u_4$ are the standard basis vectors $e_1, \dots, e_4$ and $u_5 = (0, 0, 5, -10)$. The determinant of the matrix whose columns are $v_i = (u_i, 1)$ is $6$, that is, the normalized volume of $\Delta$ is $6$.  Thus, $\Pi(\Delta)$ contains exactly $6$ integer points which are 
\begin{align*}
    &y_1  = 0
    \\&y_2 =\frac{1}{6}\left(v_3 + v_5\right) + \frac{2}{3}v_4 = (0, 0, 1, -1, 1)
    \\&y_3 =\frac{1}{3}\left(v_3 + v_4 + v_5\right) = (0, 0, 2, -3, 1)
    \\&y_4 =\frac{1}{2}\left(v_3 + v_5\right) = (0, 0, 3, -5, 1)
    \\&y_5 =\frac{2}{3}\left(v_3 + v_4 + v_5\right) = (0, 0, 4, -6, 2)
    \\&y_6 =\frac{5}{6}\left(v_3 + v_5\right) + \frac{1}{3}v_4 = (0, 0, 5, -8, 2)
\end{align*}
Consider the linear form $\ell(x) = 57x_1 + 57x_2 - 54x_3 - 21x_4$, and let $w(x) = \ell(x)^2$. Applying Equation~\eqref{eq:2}, the coefficient of $t^3$ of $h^*_{\Delta, w}$ is
\begin{align*}
    &\left(57 + 57 +\frac{5}{6}(-54 -60) + \frac{1}{3}(-21)\right)^2
    +\left(57 + 57 +\frac{2}{3}(-54 -21-60) \right)^2
    \\&+\left(57 + 57 - 21 + \frac{1}{2}(-54 -60)\right)^2
    +2\left(57 + 57 - 54 - 21 - 60 \right)^2
    \\&+2\left(57^2 + 57^2 + 54^2 + 21^2 + 60^2 \right) - \left(\frac{2}{3}(-54 - 21 -60)\right)^2
    \\&-\left(57 + 57 + \frac{1}{3}(-54 - 21 - 60)\right)^2 -\left(\frac{5}{6}(-54 -60) + \frac{1}{3}(-21)\right)^2
    \\&-\left(57 + 57 + \frac{1}{6}(-54 - 60) + \frac{2}{3}(-21)\right)^2 
    = -18
\end{align*}

Given a convex $d$-dimensional lattice polytope $P \subseteq \mathbb{R}^d$, we can construct a $(d+1)$-dimensional lattice polytope in $\mathbb{R}^{d+1}$ called the \textit{pyramid} over $P$ 
\[
\Pyr(P) = \conv \left(\{0\} \cup (P \times\{1\})\right)
\]
For a homogeneous polynomial $w:\mathbb{R}^d \to \mathbb{R}$ of degree $m$, let $\hat{w}:\mathbb{R}^{d+1} \to \mathbb{R}$ be the lifted polynomial $\hat{w}(x_1, \dots, x_{d+1}) = w(x_1, \dots, x_d)$. If we look at the weighted Ehrhart function with respect to $\hat{w}$ of the $n$-th dilate of the pyramid over $P$, we get a sum over all the smaller dilates of $P$
\[
\ehr(n\Pyr(P), \hat{w}) = \sum_{k\leq n} \ehr(kP, w)
\]
And, for the weighted Ehrhart series, by rearranging terms and summing the geometric series we get
\[
\Ehr(\Pyr(P), \hat{w}; t) = \sum_{n \geq0}\sum_{k\leq n} \ehr(kP, w)t^n = \Ehr(P, w;t) + t\Ehr(P, w;t) + \dots = \frac{\Ehr(P, w;t)}{1-t}
\]
Since $\Pyr(P)$ is dimension $d+1$ and $P$ is dimension $d$, we have 
\[
\frac{h^*_{\Pyr(P), \hat{w}}}{(1-t)^{(d+1)+m+1}} = \frac{h^*_{P, w}}{(1-t)^{d+m+1}} \implies h^*_{\Pyr(P), \hat{w}} = h^*_{P, w}
\]
Thus, we can repeatedly apply $\Pyr$ to $\Delta$ to get a polytope in every dimension $d \geq 4$ such that the weighted $h^*$-polynomial has a negative coefficient. As $\hat{w}$ is the square of the lifted linear form $\hat{\ell}$, this also disproves Conjecture~\ref{conj:tensor} for $d\geq 4$. See \cite[Section~4]{BajoEtAl2024} for details on the equivalence.

\section*{Acknowledgments}
The author would like to thank Josephine Yu for helpful discussions, guidance, and feedback.

\textbf{AI usage disclosure}: Claude Opus 5.5 was used for readability suggestions and minor proofreading.

\bibliographystyle{amsplain}
\bibliography{refs}
\end{document}